\documentclass[reqno,12pt]{amsart}

\usepackage{amsmath}
\numberwithin{equation}{section}
\usepackage{graphicx} 
\usepackage{commath}
\usepackage{algorithm2e}
\usepackage{amsthm}
\usepackage{amssymb,cite}
\usepackage{tikz}
\usepackage{latexsym}
\usepackage{comment}
\usetikzlibrary{arrows.meta}

\definecolor{gammared}{RGB}{195,63,80}
\definecolor{omegablue}{RGB}{15,101,169}
\definecolor{omegagray}{RGB}{70,103,115}

\newtheorem{theorem}{Theorem}[section]

\newtheorem{remark}{Remark}[section]
\newtheorem{definition}{Definition}[section]
\newtheorem{lemma}[theorem]{Lemma}

\title[shock development for hyperbolic system with rotation]{Shock development for One-dimensional hyperbolic systems with rotation}

\author{Zhendong Chen}

\address{School of Mathematical Sciences, South China Normal University, Guangzhou 510631, China. }
\email{zwei1218@m.scnu.edu.cn}

\author{Meiyu Wang}

\address{School of Mathematical Sciences, Shanghai Jiao Tong University, Shanghai, 200240, China. }
\email{wangmeiyu@sjtu.edu.cn}

\author{Chunjing Xie}

\address{School of Mathematical Sciences,  Ministry of Education Key Laboratory of Scientific and Engineering Computing, CMA-Shanghai, Shanghai Jiao Tong University, Shanghai, 200240, China.}
\email{cjxie@sjtu.edu.cn}

\begin{document}
\begin{abstract}
In this paper, we study the shock development problem for a non-conservative one-dimensional hyperbolic system with rotation. It is proved that for a class of non-degenerate initial data, the solutions first develop singularities, and weak entropy solutions and the associated shock waves can be constructed locally after the first singularity in the Volpert sense. One of the important observation is that the vertical velocity could have smaller jump, comparing with that of the horizontal velocity, its classical first derivatives remain bounded on the two sides of the shock. To the best of our knowledge, this is the first shock development result for a 1{D} hyperbolic system with a nontrivial rotating source term, without assuming smallness of initial data or a simple wave structure. Furthermore, when comparing with the solutions of the Burgers equation, we show that rotation may not only delay but also enhance singularity formation depending on the initial configuration. 
\end{abstract}
\maketitle
\section{Introduction and main results}
The following one-dimensional hyperbolic system with rotation, 
\begin{equation}\label{equ1}
\begin{cases}
     \partial_t u+u\partial_x u=v ,\\
    \partial_t v+u\partial_x v=-u  ,  \\
\end{cases} 
\end{equation}
was first introduced in  \cite{LiuHailiang} to describe the flow motion of the pressureless rotating shallow water system,  where $u$ denotes the fluid velocity in the $x$-direction and $v$ represents the velocity in the direction perpendicular to $x$. In fact,
the system \eqref{equ1}  can be regarded as a one-dimensional model for the general system in $\mathbb{R}^2$
\begin{equation}\label{liu}
    \partial_tU+U\cdot \nabla_{\vec{x}} U=JU\quad \text{with}\quad  J=\left(\begin{array}{cc}
        0 & 1\\
        -1 & 0
    \end{array} \right),
\end{equation}
where \(\vec{x}=(x_1,x_2)\) and \(U=(u_1,u_2)\). The system \eqref{liu} was proposed in \cite{LiuHailiang} as a typical model to study the rotation effects for the lifespan of classical solutions of the general hyperbolic system.
Clearly, the system \eqref{liu} is  exactly the subsystem for the momentum equations of the 2D pressureless rotating shallow water system, which is written as
\begin{equation*}
    \begin{aligned}        &\partial_th+\nabla_{\vec{x}}\cdot(hU)=0,\\       &\partial_t(hU)+\nabla_{\vec{x}}\cdot (hU\otimes U)=hJU.
    \end{aligned}
\end{equation*}

 If the initial data of \eqref{liu} depend only on $x_1$, \eqref{liu} is exactly the system \eqref{equ1}. Therefore,   system \eqref{equ1} can be interpreted as a one-dimensional rotating shallow water system without the pressure term. 

It is well known that, in certain regimes, rotation may prolong the lifespan of classical solutions; see \cite{LiuHailiang,shallowcheng}. In \cite{LiuHailiang}, Liu and Tadmor studied the global regularity problem for \eqref{liu}. They identified a critical threshold condition, where the global regularity is determined by the initial vorticity $\nabla\times U_0$ and the spectral gap of the velocity gradient (the difference between the eigenvalues of $\nabla_{\vec{x}} U_0$). Furthermore, they proved that all global solutions satisfying this condition are necessarily periodic in time. 

The major goal of this paper is to establish the shock formation and subsequent shock development for the system \eqref{equ1} under some generic conditions with the initial data
\begin{equation}
    \label{equ2}
    u(0,x)=u_0(x)\in C^\infty(\mathbb{R}),\quad v(0,x)=v_0(x)\in C^\infty(\mathbb{R}).
\end{equation}
The development of shock waves from smooth initial data consists of two distinct processes.

 \begin{itemize}
     \item[1).] The shock formation process, in which the solutions evolve from smooth initial data and the first singularity appears.
     \item[2).] The shock development process, in which the singularity instantaneously evolves into a discontinuous solution (cusp) together with a shock wave.
 \end{itemize}

Before we state our main results, we give a quick review of the literature on the shock formation  and development for hyperbolic equations and systems.

It was Riemann who first investigated the nonlinear effects in the 1D isentropic Euler system in \cite{Riemann1860}. He introduced the Riemann invariants and proved that wave compression leads to shock waves, where the first-order derivatives of the solutions blow up in finite time while the solutions themselves remain bounded. The singularity formation in one-dimensional hyperbolic systems was subsequently developed by Lax \cite{Lax1957} for $2\times2$ systems and John \cite{john1974} for the general $n\times n$ system. 
The study of shock formation in multidimensional hyperbolic systems and equations has advanced substantially in recent decades. We refer the readers to the following works \cite{Sideris1985,Alinhac1993,Ontheformationofshocks,BSV3Disentropiceuler,BSV3Dfulleuler,BSV2Disentropiceuler,Luk2021TheSO,luk2018shock} and the references therein for a comprehensive account of the theory of shock formation in several space dimensions. 
For shock formation in the one-dimensional rotating shallow water system, in \cite{Cheng-Qu-Xie}, it was proved that the classical solutions developed a singularity in finite time with general initial data. 
Later, singularity formation in the 2D shallow water system under radial symmetry was proved in \cite{HUANG202345}. For the critical thresholds in the 1D pressureless hyperbolic systems and related models, one can see \cite{preless1,preless2,preless3,preless4} and references therein.

The first result on the shock development for the 1D $p$-system was shown by Lebaud in \cite{lebaud} when the solution is a simple wave. The shock development for the $p$-system with more general initial data was investigated in \cite{shuxing-Liming,kongDexin}. 
Under the spherically symmetric assumption, the construction and development of a shock wave to the 3D compressible Euler system were obtained first in Yin \cite{Huicheng} and later in \cite{chrisdeve} via a geometric approach. The shock development for the restricted multidimensional irrotational solutions for the Euler system was obtained in \cite{Christodoulou2017TheSD}. 
The shock development to the multi-dimensional compressible Euler system with non-zero vorticity and entropy was achieved in \cite{shockdevelopmentBSV}. For scalar conservation laws, Yin and Zhu established results on shock formation and development for 1{D} scalar conservation laws with either polynomial or exponentially decaying initial data in \cite{Huicheng-Zhulu}. For 1-D $n\times n$ strictly hyperbolic conservation laws, the authors constructed a shock wave  with small smooth initial data in \cite{yinding}. In \cite{yindeve}, the authors constructed a weak entropy solution together with a shock surface to the 2D scalar conservation laws and then solved the shock development problem.  Recently, there have been important works \cite{speckshockdeve,vicoldeve2} involving understanding the singular boundary of the maximal globally hyperbolic development to the compressible Euler system with vorticity and entropy.

Most existing shock development results are established either for conservative systems without source terms or in settings where the source terms do not create the type of coupling present in \eqref{equ1}.  In the present problem, \eqref{equ1} is equivalent to 
\begin{equation}\label{equ1'}
     \partial_t\left(\begin{array}{c}
         u\\ 
         v
     \end{array}\right) +\partial_x\left(\begin{array}{c}
         \frac{u^2}{2}\\ 
         uv
     \end{array}\right)=\left(\begin{array}{c}
         v\\ 
         v\partial_xu-u
     \end{array}\right).
\end{equation}
Thus, the rotational source destroys the conservation of Riemann invariants, and the term $v\partial_x u$ requires a definition at discontinuities. 
The theory of nonconservative products was initiated by Volpert \cite{volpert1967spaces} and subsequently developed by Dal Maso, LeFloch, and Murat \cite{DLM1995} through a family of prescribed paths. In this paper, we adopt the Volpert product, which corresponds to the straight-line path in the framework of \cite{DLM1995}, and formulate the corresponding weak solution in Definition \ref{def:volpert}. 
This makes the analysis of shock formation and shock development of hyperbolic systems with source terms much harder.

The main purpose of this paper is to investigate the formation and subsequent development of shock waves for the rotational hyperbolic system \eqref{equ1}. Unlike strictly hyperbolic systems, the system under consideration has a repeated characteristic speed. Moreover, the presence of the rotational source term couples the two velocity components and modifies the characteristic geometry. Once discontinuities occur, the nonconservative product $u\partial_x v$ requires a suitable interpretation. We adopt the Volpert framework and construct a local compressive shock solution emerging from the first gradient singularity.

A distinctive feature of our result is that the two velocity components exhibit different singular behaviors. Under appropriate nondegeneracy and compatibility conditions on the initial data, the first spatial derivative of $u$ becomes unbounded at the first singularity, whereas the classical first derivatives of $v$ remain bounded on both sides of the developing shock. Nevertheless, both components become discontinuous after shock formation. More precisely, their jumps satisfy
\begin{equation}
\begin{aligned}
[u](t)&=-C_1(t-t_\star)^{1/2}+O(t-t_\star),\\
[v](t)&=C_2(t-t_\star)^{3/2}+O((t-t_\star)^2),
\end{aligned}
\end{equation}
where $C_1,C_2>0$ depend explicitly on the initial data. Thus, the jump in the second velocity component vanishes at a higher order than that in the first component, despite the fact that both components develop genuine discontinuities. This reveals a distinct singularity structure arising from the coupling between nonlinear transport and rotation.

The proof combines the explicit characteristic representation with a detailed analysis of the cusp geometry near the first singularity. We construct the shock curve through the Rankine--Hugoniot relation, establish precise asymptotic estimates for the solutions and their derivatives, and verify that the resulting discontinuous solution satisfies the Volpert weak formulation.
To the best of our knowledge, this constitutes the first rigorous study of shock development in a one-dimensional hyperbolic system with source terms. 

Before stating the main result, we specify the weak formulation of \eqref{equ1}.

\begin{definition}[Volpert weak solution,\cite{volpert1967spaces}]
\label{def:volpert}
Let $Q\subset\mathbb R^2_{t,x}$ be open. In the piecewise smooth class considered here, a pair $(u,v)\in BV_{\mathrm{loc}}(Q)\cap L^\infty_{\mathrm{loc}}(Q)$ is a weak solution of \eqref{equ1} if
\begin{equation}\label{volpert1}
D_tu+D_x(u^2/2)=v\,dt\,dx,\qquad
D_tv+(uD_xv)_V=-u\,dt\,dx
\end{equation}
as Radon measures on $Q$, where \(dt\,dx\) denotes two-dimensional Lebesgue measure and \(D_t,D_x\) denote distributional derivatives. The initial data \eqref{equ2} are satisfied in the sense of trace. For a jump curve $\Gamma=\{(t,\varphi(t)):t\in I\}$ with $\varphi\in C^1(I)$, write
\[
f^\pm(t)=f(t,\varphi(t)\pm),\quad [f]=f^+-f^-,\quad
\bar u=\frac{u^++u^-}{2},\quad
\langle\delta_\Gamma,\psi\rangle=\int_I\psi(t,\varphi(t))\,dt.
\]
Here \(\delta_\Gamma\) denotes the Radon measure supported on \(\Gamma\). \((uD_xv)_V\) is defined as follows,
\begin{equation}\label{volpert2}
\begin{aligned}
(uD_xv)_V
&=u v_x^{\mathrm{reg}}\,dt\,dx+
\left(\int_0^1(u^-+\theta[u])\,d\theta\right)[v]\delta_\Gamma=u v_x^{\mathrm{reg}}\,dt\,dx+\bar u[v]\delta_\Gamma,
\end{aligned}
\end{equation}
where \(\mathrm{reg}\) denotes the classical derivative off the jump curve. 
\end{definition}

Since
\begin{equation}\label{volpert3}
    D_xv=v_x^{\mathrm{reg}}\,dt\,dx+[v]\delta_\Gamma,
\qquad D_tv=v_t^{\mathrm{reg}}\,dt\,dx-\varphi'[v]\delta_\Gamma,
\end{equation}
and the bounded sources have no singular part, for any Volpert weak solution \((u,v)\) of \eqref{equ1}, it follows from \eqref{volpert1}-\eqref{volpert3} that the following jump conditions of $(u,v)$ across the jump curve hold, 
\begin{equation}
    \varphi'[u]=\tfrac12[u^2],\qquad (\varphi'-\bar u)[v]=0.
\end{equation}

Our main results in this paper are stated as follows.

\begin{theorem}
\label{theorem}
Assume that there exists an $\alpha_\star$ satisfying
\begin{equation}
    \label{equ:ND_condition}
    \begin{aligned}
    &\min v_0'(\alpha)= v^\prime_0(\alpha_\star)=-1,\quad \min u_0'(\alpha)=u^\prime_0(\alpha_\star)<0,\\ &u^{\prime\prime}_0(\alpha_\star)=v^{\prime\prime}_0(\alpha_\star)=0,\quad u^{\prime\prime\prime}_0(\alpha_\star)>0,\quad v^{\prime\prime\prime}_0(\alpha_\star)>0.
    \end{aligned}
\end{equation}
Then there exists a point $(t_\star, x_\star)$ and a unique classical solution $(u,v)$ with $u,v\in C^1([0,t_\star)\times\mathbb{R})\cap C([0,t_\star]\times\mathbb{R})$ to the Cauchy problem \eqref{equ1} and \eqref{equ2}.
\begin{enumerate}
    \item 
There exists a small $\varepsilon>0$ and a shock wave  $\Gamma:=\{(t,x)|x=\varphi(t), t\in [t_\star, t_\star+\varepsilon)\}$ with $\varphi\in C^2[t_\star,t_\star+\varepsilon)$ and $u,v$ piecewise smooth on either side, $u,v\in C^1\big(((t_\star,t_\star+\varepsilon)\times\mathbb{R})\setminus\{x=\varphi(t)\}\big)$. They satisfy the Volpert Rankine\textendash Hugoniot  conditions
\begin{equation}
    \label{equ9}
    \varphi^\prime(t)[u]=\frac{1}{2}[u^2]\quad\text{and}\quad
\varphi^\prime(t)[v]=\frac{u^++u^-}{2}[v],\quad \text{for } t> t_\star,
\end{equation}
and the entropy condition
\begin{equation}
    \label{equ10}
    u(t,\varphi(t)+)<\varphi^\prime(t)<u(t,\varphi(t)-),\quad \text{for } t> t_\star,
\end{equation}
where $f^\pm=f(t,\varphi(t)\pm)$ and $[f]=f^+-f^-$.
\item     For \((t,x)\) near $(t_\star,x_\star)$, not lying on \(\Gamma\), it holds that 
    \begin{equation}\label{equ11}
            \begin{aligned}
        &|u(t,x)-u_\star|=O\big(d^\frac{1}{6}),\quad
        |\partial_x u(t,x)|=O(d^{-\frac{1}{3}}),\quad 
        |\partial_t u(t,x)|=O(d^{-\frac{1}{3}}),
    \end{aligned}
    \end{equation}
    \begin{equation}\label{equ12}
            \begin{aligned}
       & |v(t,x)-v_\star|=O(d^{\frac{1}{3}+\frac{1}{6}\sigma}),\quad 
        |\partial_x v(t,x)|=O(1),\quad 
        |\partial_t v(t,x)|=O(d^{\frac{1}{6}\sigma}),
    \end{aligned}
    \end{equation}
    where \(u_\star=u(t_\star,x_\star)\), \(v_\star=v(t_\star,x_\star)\) and $d=|t-t_\star|^3+\big(x-x_\star-u_\star(t-t_\star)\big)^2$, \(\sigma=0\) if \(u_\star\neq0\) and \(\sigma=1\) if \(u_\star=0\).
    \end{enumerate}
    \end{theorem}

There are a few remarks in order.

\begin{remark}
\label{remark3}
Note that the initial data in \eqref{equ:ND_condition} neither assumes smallness nor requires that one family is a simple wave. 
\end{remark}

\begin{remark}
    The conditions \eqref{equ:ND_condition} ensure that
    \[\{\alpha\in \mathbb{R}\mid \partial_ \alpha x(t(\alpha),\alpha)=0,t^\prime(\alpha)=0,t^{\prime\prime}(\alpha)>0\}\neq\emptyset,\]
    where \(x(t,\alpha)\) is the characteristic of system \eqref{equ1}. These conditions do not imply continuity of $v$ across the shock; see Step 3 of the proof in Section 3. A typical example satisfying \eqref{equ:ND_condition} is $u_0=v_0=-x+\frac{1}{3}x^3$.

 The following pictures show the simulation of $u$ and $v$ for various $t$ with the initial data $u_0=v_0=-x+\frac{1}{3}x^3.$ In this case, the blow-up time can be computed as $t=\frac{\pi}{4}\approx 0.78$. It can be seen clearly that as time approaches the blow-up time, $\partial_xu$ blows up and $\partial_xv$ remains bounded (Figure \ref{fig:1}). Furthermore, after the first blow-up time, $v$ develops a smaller jump while $u$ develops a large jump.
    \begin{figure}[htb]
     	\centering
     	\includegraphics[width=0.48\linewidth]{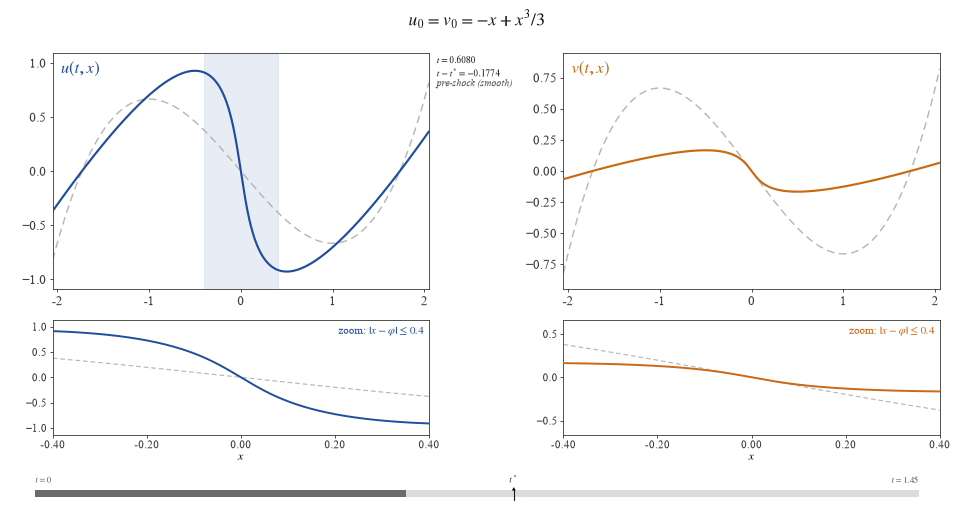}
     	\includegraphics[width=0.48\linewidth]{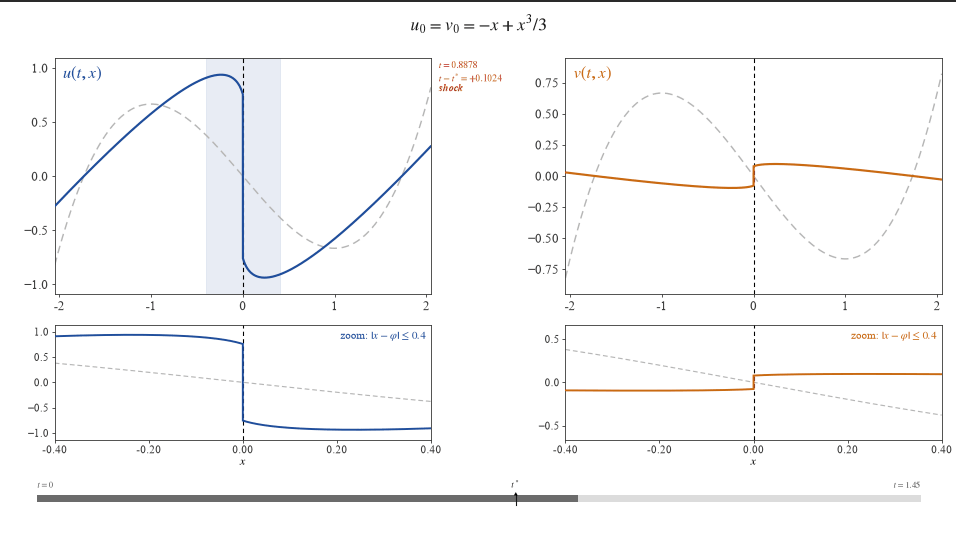}
     	\caption{The behavior of $u$ (blue line) and $v$ (orange line) near blow-up time (left $t=0.6$, right $t=0.88$) by DeepSeek V4.1-Flash}
        \label{fig:1}
     \end{figure}
\end{remark}

\begin{remark}[Rotation promotes shock formation]
     Under condition \eqref{equ:ND_condition}, the solutions to  \eqref{equ1} and \eqref{equ2} develop a shock at 
    \[
        t=t_{\star}=-\arctan\frac{1}{u_0'(\alpha)}.
    \]
    In contrast, for the corresponding system \eqref{equ1} without the rotation force, the shock forms at 
    \[
        t=\tilde{t}_{\star}=-\frac{1}{u_0'(\alpha)}.
    \]
    It is clear that $\tilde{t}_{\ast}>t_{\ast}$ for $\alpha>0$. Hence, the presence of the rotational force promotes the formation of shocks. This phenomenon can be interpreted as a resonance effect between the rotational force and the nonlinear convection terms. More generally, as discussed in the appendix, rotation may either delay or promote the first singularity depending on the initial configuration.
\end{remark}
\begin{remark}\label{rem:example}
We use the following example to illustrate the smaller jump of $v$. Consider the initial data
\[u_0(x)=v_0(x)=-x+\frac{x^3}{3}.\]
Set $\tau=t-\pi/4$. The characteristic formulas give \[x(t,\alpha)
=-\sqrt{2}\sin\tau\,\alpha
+\frac{1}{3}(1+\sqrt{2}\sin\tau)\alpha^3,\]
and
\[u(t,x(t,\alpha))
=\sqrt{2}\cos\tau\left(-\alpha+\frac{1}{3}\alpha^3\right),\quad
v(t,x(t,\alpha))=-\sqrt{2}\sin\tau\left(-\alpha+\frac{1}{3}\alpha^3\right).\]
Consequently,
\begin{equation*}
u_x=\frac{\sqrt{2}\cos\tau(\alpha^2-1)}
{-\sqrt{2}\sin\tau+(1+\sqrt{2}\sin\tau)\alpha^2},
\qquad
v_x=-\tan\tau\,u_x.
\end{equation*}
The first singularity occurs at $(t_*,x_*)=(\pi/4,0)$.
Indeed, along $\alpha=0$, as $t\uparrow t_*$,
\begin{equation}
u_x(t,0)=\cot\tau\longrightarrow-\infty,
\qquad
v_x(t,0)=-1.
\end{equation}

For $t>t_*$, the symmetric shock is located at $x=0$,
with the two outer characteristic labels
\begin{equation*}
\alpha_\pm(t)
=\pm\sqrt{\frac{3\sqrt{2}\sin\tau}
{1+\sqrt{2}\sin\tau}}.
\end{equation*}
The corresponding jumps satisfy
\[[u]=-\frac{2\sqrt{2}\cos\tau}
{1+\sqrt{2}\sin\tau}\alpha_+(t)
\sim -2^{7/4}\sqrt{3}\,\tau^{1/2},\quad
[v]=\frac{2\sqrt{2}\sin\tau}
{1+\sqrt{2}\sin\tau}\alpha_+(t)
\sim 2^{7/4}\sqrt{3}\,\tau^{3/2}.\]
Moreover, the one-sided derivatives at the shock satisfy
\begin{equation*}
u_x^\pm(t,0)\sim-\frac{1}{2\tau},
\qquad
v_x^\pm(t,0)\longrightarrow\frac12
\quad\text{as }\tau\downarrow0.
\end{equation*}
In fact, $v_x$ remains uniformly bounded on the selected
smooth branches near the shock. Thus both components develop
nonzero jumps, although the classical first derivatives of $v$
remain bounded on either side.
\end{remark}

\subsection{Key ideas and difficulties in the proof}
The main difficulties arise from the presence of the source term. As a result, the characteristic curves are no longer straight, and the Riemann invariants are not conserved along them, making the analysis of both shock formation and shock development substantially more involved. Moreover, the system is non-conservative, so the term $u\partial_x v$ must be defined at a jump. We use the Volpert product and impose \eqref{equ9} and \eqref{equ10}. The component $v$ may jump while its classical derivatives remain bounded on either side.

 To overcome these difficulties, we find that, along each characteristic curve $\frac{dx}{dt}=u$, the system reduces to the linear harmonic oscillator $\dot u = v,\; \dot v = -u$. This implies
\[u(t,x(t,\alpha))=u_0(\alpha)\cos t+v_0(\alpha)\sin t,\qquad
v(t,x(t,\alpha))=-u_0(\alpha)\sin t+v_0(\alpha)\cos t,\]
and
\[x(t,\alpha)=\alpha+v_0(\alpha)+u_0(\alpha)\sin t-v_0(\alpha)\cos t.\]
The second point is to distinguish a jump in $v$ from its classical
derivatives. In the form \eqref{equ1'}, the term $v\partial_xu$ is a non-conservative product, to be defined at a jump. To this end, we use the Volpert weak solution (Definition \ref{def:volpert}). Under the Volpert convention,
the second jump condition is $(\varphi'-\bar u)[v]=0$, where $\bar u=(u^++u^-)/2$.
The first jump condition gives $\varphi'=\bar u$, so no continuity constraint on
$v$ follows.  In fact, the proof of Theorem \ref{theorem} gives $[v]=O((t-t_\star)^{3/2})$ with a positive
leading coefficient.  In Lagrangian variables,
\begin{equation}
    \frac{\partial v}{\partial x}=\frac{\partial_{\alpha}v}{\partial_{\alpha}x}=
    \frac{\partial_{\alpha}v}{1+v_0'(\alpha)-\partial_{\alpha}v}.
\end{equation}
Since $\partial_\alpha x$ vanishes at shock formation, the numerator
$\partial_\alpha v$ must vanish at the same point in order to prevent $v$ from
developing the same singularity as $u$.  This is the reason for the compatibility
condition $v_0'(\alpha_\star)=-1$ in \eqref{equ:ND_condition}.  Under this
condition, $\partial_xu$ blows up while $\partial_xv$ remains bounded, which is
one of the main features for the solution of the system.

To construct the shock wave after the blow-up point $(x_\star,t_\star)$, we locate the envelopes of characteristics by applying the implicit function theorem to $\partial_\alpha x=0$, and a uniform estimate $\alpha_\pm-\alpha_\star=O(d^{1/6})$ is obtained.  
 These estimates allow us to expand the Rankine--Hugoniot relation near $(t_\star,x_\star)$ and obtain the local
regularity of the shock curve,
\[
    \varphi(t)=x_\star+u_\star(t-t_\star)+O((t-t_\star)^2).
\]
At the same time, the cusp expansion yields the pointwise estimates for $u$,
$v$, and their derivatives stated in Theorem~\ref{theorem}.  The classical first
derivatives of $v$ remain bounded on each side; $v$ itself has a jump.  Its
singular measures cancel in the Volpert equation, as verified in Step 3 of the proof of Theorem~\ref{theorem} in Section 3.

The rest of the paper is organized as follows. Section 2 provides the necessary preliminary material. Section 3 is devoted to the proof of the main theorem. In the appendix, we compare the solutions of  \eqref{equ1} with those of the Burgers equation, which can be regarded as \eqref{equ1} without rotating force. 

\section{Analysis of Characteristics}
Define the characteristic of the system \eqref{equ1} as 
\begin{equation}
    \frac{d}{dt}x(t)=u(t,x(t)),\quad x(0)=\alpha.\label{chara}
\end{equation}
Denote  $\dot{}=\partial_t +u\partial_x$. The system \eqref{equ1} can be written as
\begin{equation}\label{equ5}
\begin{cases}
     \dot{u}(t,x(t))=v(t,x(t)),\\
     \dot{v}(t,x(t))=-u(t,x(t)).
\end{cases}
\end{equation}
Solving the ODE system \eqref{equ5} yields
\begin{equation}\label{equ6}
\begin{aligned}
    u(t,x(t,\alpha))=&u_0(\alpha)\cos t+v_0(\alpha)\sin t,\\
    v(t,x(t,\alpha))=&-u_0(\alpha)\sin t+v_0(\alpha)\cos t.
\end{aligned}
\end{equation}
It follows from \eqref{chara} that the characteristics $x(t,\alpha)$ are
\begin{equation}
    \label{equ7}
    x(t,\alpha)=\alpha+v_0(\alpha)+u_0(\alpha)\sin t-v_0(\alpha)\cos t=\alpha+v_0(\alpha)-v(t,x(t,\alpha)),
\end{equation}
and 
\begin{equation}
    \label{equ8}
 \partial_ \alpha x(t,\alpha)=1+v_0'(\alpha)-\partial_{\alpha}v(t,\alpha)=1+v^\prime_0(\alpha)-\sqrt{(u_0^{\prime}(\alpha))^2+(v_0^{\prime}(\alpha))^2}\sin(t-\beta(\alpha)),
\end{equation}
where \(\beta(\alpha)\in(-\frac{\pi}{2},\frac{\pi}{2})\) is determined by \(u_0'(x)<0\) and \(v'_0(x)\) as follows
\begin{equation*}
\begin{aligned}
     &\cos\beta=\frac{-u_0'(\alpha)}{\sqrt{(u_0^{\prime}(\alpha))^2+(v_0^{\prime}(\alpha))^2}}, \quad\sin\beta=\frac{-v_0'(\alpha)}{\sqrt{(u_0^{\prime}(\alpha))^2+(v_0^{\prime}(\alpha))^2}}, \\
     &\beta(\alpha)=\arctan\frac{v^\prime_0(\alpha)}{u^\prime_0(\alpha)}. 
\end{aligned}
\end{equation*}
Therefore, if there exists an $\alpha\in\mathbb{R}$ satisfying
\begin{equation}
    \label{equ3}
   (1+v_0^{\prime}(\alpha))^2\leq (u_0^{\prime}(\alpha))^2+(v_0^{\prime}(\alpha))^2,
\end{equation}
then there exist two characteristics emanating from $(0,\alpha_1)$ and $ (0,\alpha_2)$ such that they intersect at a common point $(t_0,x_0)$ in the $(x,t)$ plane, i.e., $ \partial_ \alpha x(t,\alpha)=0$. We call inequality \eqref{equ3} the critical threshold condition. Note that when $\partial_ \alpha x(t,\alpha)=0$, as a function of $\alpha$, $t$ can be solved as
\begin{equation}\label{equ:time}
    t=\beta(\alpha)+\arcsin\Big(\frac{1+v_0'(\alpha)}{\sqrt{(u_0'(\alpha))^2+(v_0'(\alpha))^2}}\Big).
\end{equation}

Define $I=\{\alpha\in\mathbb{R}|  \partial_ \alpha x(t,\alpha)=0\}$. Let $E$ be the collection of all local minimum points of $t(\alpha)$, for $\alpha\in I$, i.e.,
$$E=\{\alpha\in I|t^\prime(\alpha)=0,t^{\prime\prime}(\alpha)>0\}, $$
and 
$$\alpha_\star\in E,\quad t_\star=t(\alpha_\star)=\min_{\alpha\in E}\{t(\alpha)\},\quad x_\star=x(t_\star,\alpha_\star).$$

Given that the set $I$ is non-empty, the set $E$ must be non-empty provided that the following conditions are satisfied at the point $\alpha_\star$,
\begin{equation}
    \label{equ4}
   v^{\prime\prime}_0(\alpha_\star)(1-\cos {t_\star})+u^{\prime\prime}_0(\alpha_\star)\sin{t_\star}=0,
\end{equation}
and
\begin{equation}
    \label{equ4-1}
\big(v^{\prime\prime\prime}_0(\alpha_\star)(1-\cos {t_\star})+u^{\prime\prime\prime}_0(\alpha_\star)\sin{t_\star}\big)(u^\prime_0(\alpha_\star)\cos{t_\star}+v^\prime_0(\alpha_\star)\sin{t_\star})<0.
\end{equation}

\begin{remark}
When assumption \eqref{equ3}  does not hold,   the existence of a global smooth solution was obtained in \cite{LiuHailiang}.
\end{remark}

\begin{remark}
    To ensure that the set $E$ is nonempty, it is necessary that conditions \eqref{equ3}, \eqref{equ4} and \eqref{equ4-1} hold. Under the condition \eqref{equ:ND_condition}, it follows from $ \partial_ \alpha x(0,\alpha_\star)=1>0$ and $\partial_ \alpha x(\frac{\pi}{2},\alpha_\star)=u^\prime_0(\alpha_\star)<0$ that  $t_\star\in(0,\frac{\pi}{2})$. Differentiating \eqref{equ:time} yields
    $$t^\prime(\alpha)=\frac{v_0^{\prime\prime}u_0^\prime-u_0^{\prime\prime} v_0^\prime}{(u_0^\prime)^2+(v_0^\prime)^2}+\frac{v_0^{\prime\prime}((u_0^\prime)^2-v_0^\prime)-(1+v_0^\prime)u_0^\prime u_0^{\prime\prime}}{((u_0^\prime)^2+(v_0^\prime)^2)\sqrt{(u_0^\prime)^2-2v_0^\prime-1}}.$$
Therefore, one has \[t^\prime(\alpha_\star)=0,\quad \left. t^{\prime\prime}(\alpha_\star)=\frac{v_0^{\prime\prime\prime}(u_0^\prime+\sqrt{(u_0^{\prime})^2+1})+u_0^{\prime\prime\prime}}{(u_0^{\prime})^2+1}\right|_{\alpha_\star}>0,\quad\alpha_\star\in E.\]
\end{remark}

The following lemma shows the critical threshold condition \eqref{equ3} indeed yields the intersection of characteristics ( i.e., the occurrence of a singularity).
\begin{lemma}
\label{lemma1}
If there exists an $\alpha\in\mathbb{R}$ such that \eqref{equ3} holds, then the characteristics will intersect within finite time.
\end{lemma}
\begin{proof}
  It follows from \eqref{equ8} and $|\sin(t-\beta(\alpha))|\leq 1$ that there exists a $t\in(0,2\pi)$ such that  $\partial_ \alpha x(t,\alpha)=0$. Therefore, the characteristics intersect if and only if the condition \eqref{equ3} holds.
\end{proof}

Starting from the roots $\alpha=\eta_\pm(t) $ of the equation $ \partial_ \alpha x(t,\alpha)=0$, we derive the expressions for the envelopes $x_\pm(t)=x(t,\eta_\pm(t) ) $ of the characteristics originating from the cusp point (blow-up point).
In \cite{kongDexin}, it was proved that the solutions of $2\times2$ quasi-linear hyperbolic systems form blow-ups of cusp type, and they constructed the envelope of characteristics of the same family.

\begin{remark}
For arbitrarily small $0<\varepsilon<1$, since $t^\prime(\alpha_\star)=0,t^{\prime\prime}(\alpha_\star)>0$, there exist $\alpha_1,\alpha_2\in(\alpha_\star-\varepsilon,\alpha_\star+\varepsilon)(\alpha_1<\alpha_2)$ such that $t(\alpha_1)=t(\alpha_2)>t(\alpha_\star)$. Then the equation $ \partial_ \alpha x(t,\alpha)=0$ has two roots $\alpha=\eta_\pm(t)$ for $t>t_\star$.

It follows from $\partial_ \alpha x(t,\alpha)=0$ that \[x^\prime_\pm(t)=u(t,x(t,\eta_\pm))+\partial_ \alpha x(t,\alpha)\eta^\prime_\pm(t)=u(t,x_\pm(t)).\] Hence $x_\pm(t)$ are envelopes of the characteristics.
\end{remark}

\begin{lemma}
    \label{lemma2}
  Let \[a=\left. \sqrt{(u_0^{\prime})^2+1}\right|_{\alpha_\star}>1,\quad \left.b=\frac{v^{\prime\prime\prime}_0(a+ u^\prime_0)+u^{\prime\prime\prime}_0}{6a}\right|_{\alpha_\star}>0,\quad \left.c=\frac{v^{(4)}_0(a+ u^\prime_0)+ u^{(4)}_0}{6a}\right|_{\alpha_\star}.\]
  For any arbitrarily small $\varepsilon>0$, the following statements hold. \par
    \noindent(i) The equation \eqref{equ8} has two roots $\alpha=\eta_\pm(t) \in C^3(t_\star,t_\star+\varepsilon)\cap C^\frac{1}{2}[t_\star,t_\star+\varepsilon)$,
    \begin{equation}
        \label{equ13}
        \eta_\pm(t)=\alpha_\star\pm\sqrt{\frac{a}{3b}}(t-t_\star)^\frac{1}{2}-\frac{ac}{18b^2}(t-t_\star)+o(t-t_\star).
    \end{equation}
   
   \noindent (ii)  Let $x_\pm(t)=x(t,\eta_\pm(t) ) $. Then $x_\pm(t) \in C^3(t_\star,t_\star+\varepsilon)\cap C^{\frac{3}{2}}[t_\star,t_\star+\varepsilon)$ admit the following expansions
   \begin{equation} \label{equ14} 
       x_\pm(t)=x(t,\eta_\pm)=x_\star+u_\star(t-t_\star)\mp\frac{2a}{3}\sqrt{\frac{a}{3b}}(t-t_\star)^\frac{3}{2}+O\big((t-t_\star)^2\big) .  
   \end{equation} \end{lemma}
\begin{proof}
    It has been already known that $\partial_ \alpha x(t_\star,\alpha_\star)=0$. Differentiating $\partial_ \alpha x(t,\alpha)$ in equation \eqref{equ8}  with respect to $\alpha$ and $t$ and evaluating at $(t_\star,\alpha_\star)$ gives
\[\left. \left( \partial_\alpha^2 x, \ \partial_{t\alpha}^2 x, \ \partial_\alpha^3 x, \ \partial_{t\alpha^2}^3 x, \ \partial_{t^2\alpha}^3 x, \ \partial_\alpha^4 x \right)^T \right|_{(t_\star,\alpha_\star)}= (0, -a, 6b, 0, 0, 6c)^T,\]
    the above results follow from the assumption \eqref{equ:ND_condition}. Hence for \(t>t_\star\), the Taylor expansion of $\partial_ \alpha x(t,\alpha)  $ near the point $(t_\star,\alpha_\star)$ is
\begin{equation*}
       \partial_ \alpha x(t,\alpha) =-a(t-t_\star)+3b(\alpha-\alpha_\star)^2+c(\alpha-\alpha_\star)^3 +o\big((t-t_\star)^2+(\alpha-\alpha_\star)^3\big)=0.
   \end{equation*}
Denote $s=(t-t_\star)^\frac{1}{2},z=\frac{\eta-\alpha_\star}{s}$, where $\eta$ is the root of $ \partial_ \eta x(t,\eta) =0$. Dividing the above equation  by $s^2$ yields   $$F(s,z):=\frac{\partial _\eta x(t,\eta)}{s^2}=-a+3bz^2+cz^3s+o(s^2+z^3s)=0.$$
Since $a> 1$ and $b>0$, the roots of $F(0,z)=0$ are $z^0_\pm=\pm\sqrt{\frac{a}{3b}}$. Taking the partial derivatives of $F(s,z)$ with respect to $s$ and $z$, and evaluating them at $(s,z)=(0,z^0_\pm)$ gives
\begin{equation*}
       \left. \partial_ s F(s,z)\right|_{(0,z^0_\pm)}=\pm c\left(\frac{a}{3b}\right)^{\frac{3}{2}},\quad\left. \partial_ z F(s,z)\right|_{(0,z^0_\pm)}=\pm 6b\sqrt{\frac{a}{3b}}\neq0.
   \end{equation*}
By the implicit function theorem, $z_\pm=z_\pm(s)$ is a function with respect to $s$ in a neighborhood of $s=0$, and $\partial_ s z_\pm(0)=-\frac{\partial_ s F}{\partial_ z F}(0,z^0_\pm)=-\frac{ac}{18b^2}$. One has
\begin{equation*}
     z_\pm(s)=z_\pm^0(0)+\partial_ s z_\pm(0)s+o(s)=\pm\sqrt{\frac{a}{3b}}-\frac{ac}{18b^2}s+o(s).
\end{equation*}
It follows from $z=\frac{\eta-\alpha_\star}{s}$ that
    $$\eta_\pm(t)=\alpha_\star\pm\sqrt{\frac{a}{3b}}(t-t_\star)^\frac{1}{2}-\frac{ac}{18b^2}(t-t_\star)+o(t-t_\star).$$
Then $\eta_\pm(t)\in C^{\frac{1}{2}}[t_\star, t_\star+\varepsilon)$, and $\eta_\pm(t)\in C^3(t_\star, t_\star+\varepsilon)$ follows by applying the implicit function theorem to $F(s,z)=0$.

Similarly,  the Taylor expansion of $x(t,\alpha)  $ near point $(t_\star,\alpha_\star)$ is
\begin{equation}\label{equ15}
       \begin{aligned}
           x(t,\alpha) =&x_\star +u_\star(t-t_\star)-a(t-t_\star)(\alpha-\alpha_\star)+\frac{1}{2}v_\star(t-t_\star)^2+b(\alpha-\alpha_\star)^3 \\
           &-\frac{1}{6}u_\star(t-t_\star)^3+\frac{c}{4}(\alpha-\alpha_\star)^4+o\big((t-t_\star)^3+(\alpha-\alpha_\star)^4\big).\\
       \end{aligned}
   \end{equation}
Substituting the expression of $\eta_\pm(t)$  into the above $x(t,\eta_\pm(t))$ yields \eqref{equ14} and $x_\pm(t) \in C^{\frac{3}{2}}[t_\star,t_\star+\varepsilon)$. Applying the implicit function theorem to \eqref{equ15} yields that $x_\pm(t) \in C^3(t_\star,t_\star+\varepsilon)$.  
\end{proof}

To estimate $u,v$, and their derivatives with respect to $t$ and $x$ near the blow-up point, it is essential to determine the intersection point $\alpha$ where the characteristics, emanating from $(t,x)$ near the blow-up point, intersect the \(x\)-axis. 

Starting from an arbitrary point $(t,x)$ on the shock curve $\Gamma$, the characteristics intersect the \(x\)-axis at at least two distinct points which are denoted by $\alpha_\pm$. The following lemma provides the estimates for $\alpha_\pm$.

Before proceeding with the lemma, we introduce a transformation 
\begin{equation}
    \label{equ16}
    s=(t-t_\star)^\frac{1}{2},\quad \mu=\frac{\alpha-\alpha_\star}{s},\quad \lambda=\frac{x-x_\star-u_\star(t-t_\star)}{s^3}.
\end{equation}
\begin{remark}
     The Jacobian matrix for the transform $(x, t, \alpha)\to(\lambda, s, \mu)$ is
\[
\frac{\partial (\lambda, s, \mu)}{\partial(x, t, \alpha)} =
\begin{bmatrix}
\frac{1}{s^3} & -\frac{u_\star}{s^3}- \frac{3}{2} \lambda s^{-2} & 0 \\
0 & \frac{1}{2s} & 0 \\
0 & -\frac{\mu}{2s^2} & \frac{1}{s}
\end{bmatrix}.
\]
Then,
\[
\det \left( \frac{\partial(\lambda, s, \mu)}{\partial(x, t, \alpha)} \right) = \frac{1}{2s^5}>0.
\]
\end{remark}
\begin{lemma}
    \label{lemma3}
    For small $\varepsilon_1,\varepsilon_2>0$, if $s<\varepsilon_1,|\lambda|<\varepsilon_2$, then $\alpha_\pm$ have the following expansions
    \begin{equation}
        \label{equ17}
        \alpha_\pm(s,\lambda)=\alpha_\star\pm\sqrt{\frac{a}{b}}s+\frac{\lambda s}{2a}-\frac{2v_\star b^2+a^2c}{8ab^2}s^2+O(s^3+s\lambda^2).
    \end{equation}
Furthermore, there exists $C_i=C_i(\varepsilon_1,\varepsilon_2)>0,i=1,2,$ such that 
    \begin{equation}
        \label{equ19}
       C_1 s\leq |\alpha_\pm(s,\lambda)-\alpha_\star|\leq C_2 s.
    \end{equation}
    \end{lemma}
    \begin{remark}
 Lemma \ref{lemma3} can be proved either via the implicit function theorem in \cite{shuxing-Liming}, or via the unfolding theorem developed in \cite{shuxing-Liming} and \cite{Nakane}, respectively.
    \end{remark}
    \begin{proof}[Proof of Lemma \ref{lemma3}]
        Under the transformation \eqref{equ16}, the characteristic equation \eqref{equ15} is equivalent to 
\begin{equation*}
   f(s,\lambda,\mu):=-a\mu+\frac{v_\star}{2}s+b\mu^3-\frac{u_\star}{6}s^3+\frac{c}{4}\mu^4s-\lambda+o(\mu^4s+s^3)=0.
\end{equation*}
Denote the roots of $f(0,0,\mu)=\mu(-a+b\mu^2)=0$ by $\mu^0_\pm=\pm\sqrt{\frac{a}{b}}$ and $\mu^0_c=0$. The straightforward computations yield
\begin{equation*}
        \left.(\partial_ s f,\partial_ \lambda f,\partial _\mu f)\right|_{(s,\lambda,\mu)=(0,0,\mu^0_\pm)}=(\frac{1}{2}v_\star+\frac{a^2c}{4b^2},-1,2a).
   \end{equation*}
By the implicit function theorem, in a neighborhood of $(s,\lambda)=(0,0)$, $\mu_\pm=\mu^0_\pm(s,\lambda)$ is a function of $s$ and $\lambda$. Furthermore, one has
$$\mu_\pm(s,\lambda)=\mu^0_\pm+\partial_s \mu_\pm(0,0)s+\partial_\lambda \mu_\pm(0,0)\lambda+O(s^2+\lambda^2),$$
 where the coefficients are 
\begin{equation*}
       \begin{aligned}
       &\partial_s \mu_\pm(0,0)=-\frac{\partial_ s f}{\partial _\mu f}(0,0,\mu^0_\pm)=-\frac{2v_\star b^2+a^2c}{8ab^2},\\
       &\partial_\lambda \mu_\pm(0,0)=-\frac{\partial_ \lambda f}{\partial _\mu f}(0,0,\mu^0_\pm)=\frac{1}{2a}.
\end{aligned}
\end{equation*}
Thus we have
\begin{equation}
\label{equ18} \mu_\pm(s,\lambda)=\pm\sqrt{\frac{a}{b}}+\frac{\lambda }{2a}-\frac{2v_\star b^2+a^2c}{8ab^2}s+O(s^2+\lambda^2).
\end{equation}
It follows from the transformation  \eqref{equ16} and  \eqref{equ18} that  \eqref{equ17} holds. 
\end{proof}

For $t<t_\star$, the implicit function theorem fails in the proof of Lemma \ref{lemma3}. To address this and derive an estimate for \(\alpha-\alpha_\star\), we introduce the transformation $$\bar{s}=(t_\star-t)^{\frac{1}{2}},\quad \bar{\mu}=\frac{\alpha-\alpha_\star}{\bar{s}},\quad\bar{\lambda}=\frac{x-x_\star-u_\star(t-t_\star)}{\bar{s}^3}.$$
\begin{lemma}
    \label{lemma4}
    For $M\in(-\infty,+\infty)$ and arbitrarily small $\varepsilon>0$, if  $\bar{s}<\varepsilon$, $|\bar{\lambda}-M|<\varepsilon $, then there exists a $\mu_0\in(-\infty,+\infty)$ such that
    \begin{equation}
        \label{equ19-1}
        \begin{aligned}
            \bar{\mu}(\bar{s},\bar{\lambda})=&\mu_0-\frac{1}{a+3b\mu_0^2}\Big(\big(\frac{1}{2}v_\star+\frac{c}{4}\mu_0^4\big)\bar{s}-(\bar{\lambda}-M)\Big)+O(\bar{s}^2+(\bar{\lambda}-M)^2),\\
            \alpha_\pm-\alpha_\star=&O(\bar{s}).\\
        \end{aligned}
    \end{equation}

\end{lemma}
\begin{proof}
Set 
\begin{equation*}
    \bar{f}(\bar{s},\bar{\lambda},\bar{\mu}):=a\bar{\mu}+\frac{v_\star}{2}\bar{s}+b\bar{\mu}^3+\frac{u_\star}{6}\bar{s}^3+\frac{c}{4}\bar{\mu}^4\bar{s}-\bar{\lambda}+o(\bar{\mu}^4\bar{s}+\bar{s}^3)=0.
\end{equation*}
For any $M\in(-\infty,+\infty)$, since the function $\bar{f}(0,M,\bar{\mu}):=a\bar{\mu}+b\bar{\mu}^3-M$ is monotonically increasing on the interval $(-\infty,+\infty)$, there exists a unique root $\mu_0\in(-\infty,+\infty)$ such that \(\bar{f}(0,M,\mu_0)=0\). Furthermore,
\begin{equation*}
       \begin{aligned}
          \left.(\partial_{\bar{s}}\bar{f},\partial_{\bar{\lambda}}\bar{f},\partial _{\bar{\mu}}\bar{f})\right  |_{(\bar{s},\bar{\lambda},\bar{\mu})=(0,M,\mu_0)}=(\frac{1}{2}v_\star+\frac{c}{4}\mu_0^4,-1,a+3b\mu_0^2).
       \end{aligned}
   \end{equation*}
For  $\bar{s}<\varepsilon$, $|\bar{\lambda}-M|<\varepsilon $, there exists a unique function $\bar{\mu}(\bar{s},\bar{\lambda})$ satisfying $\bar{f}(\bar{s},\bar{\lambda},\bar{\mu}(\bar{s},\bar{\lambda}))=0$, and  
\begin{equation*}
    \begin{aligned}
        \bar{\mu}(\bar{s},\bar{\lambda})=&\mu_0+\partial_{\bar{s}}\bar{\mu}(0,M)\bar{s}+\partial_{\bar{\lambda}}\bar{\mu}(0,M)(\bar{\lambda}-M)+O(\bar{s}^2+(\bar{\lambda}-M)^2)=O(1),\\
        \alpha_\pm-\alpha_\star=&\bar{\mu}(\bar{s},\bar{\lambda})\bar{s}.
    \end{aligned}
\end{equation*}
Therefore, the expression  \eqref{equ19-1} holds.
\end{proof}

\begin{figure}[htbp]
    \centering
    \begin{tikzpicture}[scale=1.1, >=stealth]
		
		\draw[->, black] (0,0) -- (5.5,0) node[right] {$x$};
		\draw[->, black] (0,0) -- (0,4) node[above] {$t$};
        \draw(2.5,2)circle(1.5 cm);
		
		 \draw[black](0.5,0.0)to[out=20,in=260](2.5,2);
		 \draw[black](2.5,2.0)to[out=100,in=340](0.2,4);
        \draw[black](2.5,2.0)to[out=75,in=200](5.0,4);
        \draw[black](2.5,2.0)to[out=280,in=150](3.8,0); 
        \draw[black](2.5,2.0)to[out=85,in=240](3.1,4.2);
        \draw[black](2.5,2.0)to[out=80,in=200](4.2,4.2);
         \draw[black](2.5,2.0)to[out=95,in=300](1.8,4.2);

         \draw[red,<->](2.16,2.8)to[bend left=45](2.74,2.8);
         \draw[blue,<->](2.3,3.1)to[bend left=30](3,2.92);
         \draw[black,<->](2.03,2.98)to[bend left=-30](2.0,0.9);
         \draw[black,<->](3.1,3.05)to[bend left=30](2.85,0.9);
         \draw[black,<->](2.14,1.1)to[bend left=-30](2.78,1.1);

         \node[red, below, font=\small] at (2.2, 3.5) {\tiny{\(\Omega_1\)}};
          \node[blue, below, font=\small] at (3, 3.5) {\tiny{\(\Omega_2\)}};
         \node[black, below, font=\small] at (1.52, 2.3) {\tiny{\(\Omega_5\)}};
         \node[black, below, font=\small] at (3.5, 2.3) {\tiny{\(\Omega_3\)}};
          \node[black, below, font=\small] at (2.5, 1.1) {\tiny{\(\Omega_4\)}};

          \node[black, below, font=\small] at (0.8, 0.6) {\tiny{\(C_3\)}};
          \node[black, below, font=\small] at (4, 1.6) {\tiny{\(\Omega\)}};
          \node[black, below, font=\small] at (3.8, 0.5) {\tiny{\(C_2\)}};
          \node[black, below, font=\small] at (0.8, 4.2) {\tiny{\(C_4\)}};
          \node[black, below, font=\small] at (4.8, 4.0) {\tiny{\(C_1\)}};
          \node[black, below, font=\small] at (4.2, 4.6) {\tiny{\(x_-(t)\)}};
           \node[black, below, font=\small] at (2.2, 4.6) {\tiny{\(x_+(t)\)}};
           \node[black, below, font=\small] at (3.2, 4.6) {\tiny{\(\varphi(t)\)}};
        \filldraw (2.5, 2) circle (1pt) node[below]{\tiny{\((t_\star,x_\star)\)}};
	\end{tikzpicture}
    \caption{Decomposition of \(\Omega\)}
    \label{fig:decomposition}
\end{figure}
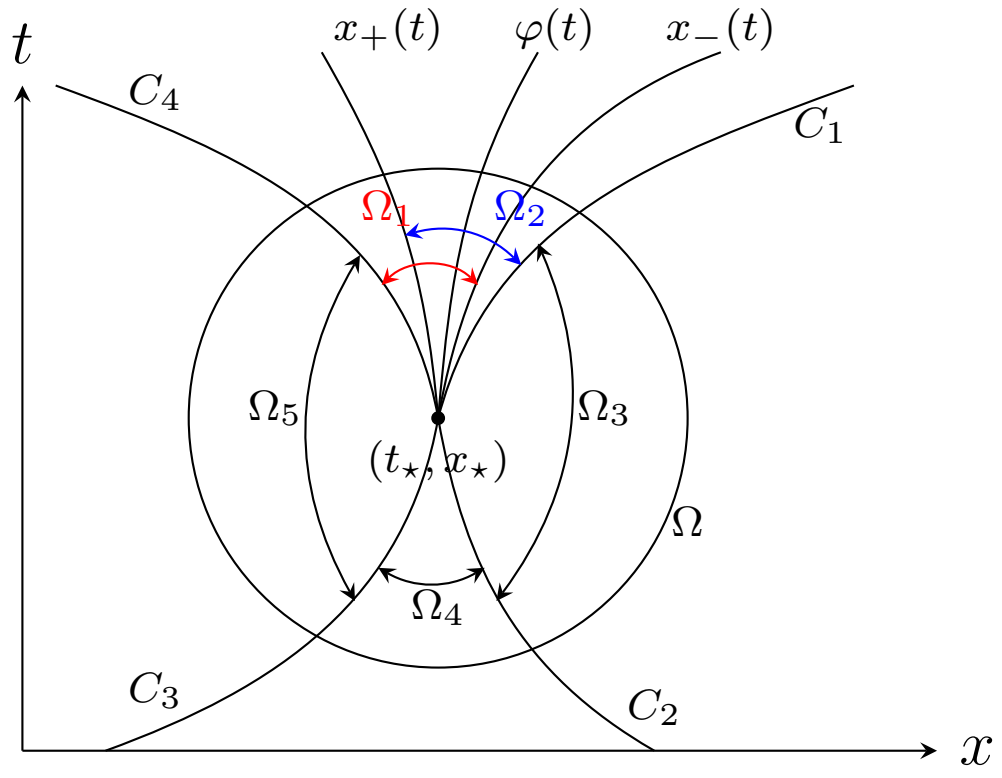

Let 
\begin{equation*}
    \begin{aligned}
        &C_1=\{(t,x)|\xi=\delta_2^{-\frac{1}{2}}(t-t_\star)^{\frac{1}{2}},t>t_\star\},\quad C_2=\{(t,x)|t_\star-t=\delta_2\xi^{2},\xi>0\},\\
        &C_3=\{(t,x)|t_\star-t=\delta_2(-\xi)^{2},\xi<0\},\quad C_4=\{(t,x)|-\delta_2^{-\frac{1}{2}}(t-t_\star)^{\frac{1}{2}}=\xi,t>t_\star\},\\
    \end{aligned}
\end{equation*}
and
\begin{align*}
\Omega_1 &= \Omega \cap \{(t, x) \mid -\delta_2^{-1/2}(t - t_\star)^{1/2} < \xi < \xi(t, x_-(t))\}, \\
\Omega_2 &= \Omega \cap \{(t, x) \mid \xi(t, x_+(t)) < \xi < \delta_2^{-1/2}(t - t_\star)^{1/2}\}, \\
\Omega_3 &= \Omega \cap \{(t, x) \mid 0 < \xi < \delta_1, \ |t - t_\star| < \delta_2 \xi^2\}, \\
\Omega_4 &= \Omega \cap \{(t, x) \mid \delta_2 |\xi|^2 < t_\star - t, \ t < t_\star\}, \\
\Omega_5 &= \Omega \cap \{(t, x) \mid -\delta_1 < \xi < 0, \ |t - t_\star| < \delta_2 (-\xi)^2\}.
\end{align*}
where $\xi=\xi(t,x)=(x-x_\star-u_\star(t-t_\star))^{\frac{1}{3}}$, $\delta_1,\delta_2$ are the constants obtained in the following Lemma \ref{lemma5}. Consider a sufficiently small neighborhood $\Omega$ of $(t_\star,x_\star)$, \(\Omega=\cup_{i=1}^5\Omega_i\),  
$\Omega$ is decomposed into the regions shown in Figure \ref{fig:decomposition}.

Having established the estimates for $\alpha_\pm-\alpha_\star$ in $\Omega_1\cup\Omega_2$, we now turn to deriving the estimate for \(\alpha-\alpha_\star\) in $\Omega_3\cup\Omega_5$. Set
\begin{equation}\label{tarnsformation-2}
    \xi=(x-x_\star-u_\star(t-t_\star))^{\frac{1}{3}},\quad\nu_1=\frac{t-t_\star}{\xi^2},\quad\nu_2=\frac{\alpha-\alpha_\star}{\xi}.
\end{equation}

The characteristics are equivalent to
$$f_1(\xi,\nu_1,\nu_2):=-1-a\nu_1\nu_2+\frac{v_\star}{2}\nu_1^2\xi+b\nu_2^3+\frac{c}{4}\nu_2^4\xi+o(\nu_1^2\xi+\nu_2^3)=0.$$
One has the following lemma about the estimate for $\alpha-\alpha_\star$.

\begin{lemma}
    \label{lemma5}
 For small $\delta_1,\delta_2>0$, if $|\xi|<\delta_1 $ and $ |\nu_1|<\delta_2$, then 
 \begin{equation}
     \label{equ19-2}
     \alpha-\alpha_\star=\xi(b^{-\frac{1}{3}}+\frac{1}{3}ab^{-\frac{2}{3}}\nu_1-\frac{c}{12}b^{-\frac{5}{3}}\xi)+O(\xi^3+\xi\nu_1^2).
 \end{equation}
 \end{lemma}
\begin{proof}
Since $\nu_2^0=b^{-\frac{1}{3}}$ is the root of $f_1(0,0,\nu_2)=0$, and $\partial_{\nu_2}f_1(0,0,\nu_2^0)=3b^{\frac{1}{3}}\neq0$,\begin{equation*}
       \begin{aligned}
           \partial_{\nu_1} f_1(0,0,\nu_2^0)=-ab^{-\frac{1}{3}},\quad\partial_\xi f_1(0,0,\nu_2^0)=\frac{c}{4}b^{-\frac{4}{3}}.\\
       \end{aligned}
   \end{equation*}
By the implicit function theorem, $\nu_2=\nu_2(\xi,\nu_1)$ is a function of $\xi$ and $\nu_1$. Furthermore, the first-order Taylor expansion of $\nu_2$ at $(0,0)$ is given by
   $$\nu_2(\xi,\nu_1)=b^{-\frac{1}{3}}+\frac{1}{3}ab^{-\frac{2}{3}}\nu_1-\frac{c}{12}b^{-\frac{5}{3}}\xi+O(\xi^2+\nu_1^2).$$
   Therefore \eqref{equ19-2} holds.
\end{proof}

 With the conclusions of Lemmas \ref{lemma3}-\ref{lemma5}, one can estimate the behavior of the solutions and their derivatives near the blow-up point.
 
\section{Formation and Construction of the shock waves}

Now we are ready to prove Theorem \ref{theorem}. The proof is divided into three steps. In the first step, we study the regularity of the shock curve \(x=\varphi(t)\). In step 2, we establish estimates for the solution \((u,v)\) and its derivatives near the blow-up point. The last step verifies that the constructed shock solution satisfies the definition of a weak solution in the sense of Volpert.

\begin{proof}[Proof of Theorem \ref{theorem}]
Step 1. Set $s=\sqrt{t-t_\star} , \lambda(s)=\frac{\varphi(t)-x_\star-u_\star s^2}{s^3}$. The first Rankine\textendash Hugoniot  relation in \eqref{equ9} gives
\[\varphi'(t)=\frac{1}{2}(u^++u^-)=u_\star-\frac{a}{2}(\alpha_+(t,\varphi)-\alpha_\star+\alpha_-(t,\varphi)-\alpha_\star)+v_\star(t-t_\star)+o(t-t_\star),\]
since \(\alpha_\pm-\alpha_\star\) is given by \eqref{equ17}, one can obtain \begin{equation}\label{equ:phi-1}
    \varphi'(t)=u_\star-\frac{\lambda s}{2}+O(s^2).
\end{equation}
Differentiating $\varphi(t)=x_\star+u_\star s^2+\lambda(s)s^3$ with respect to $t$ yields
\begin{equation}\label{equ:phi-2}
        \varphi^\prime(t)=\frac{\lambda^\prime s^2}{2}+\frac{3s\lambda}{2}+u_\star.
\end{equation}
It follows from the above results \eqref{equ:phi-1} and \eqref{equ:phi-2} that $(s^4\lambda)^\prime=O(s^4)$, then
$$\lambda(s)=s^{-4}\int_{0}^s O(w^4)dw=O(s),\quad \lambda(0)=0.$$
Therefore, $\varphi(t)-x_\star-u_\star s^2=s^3\lambda(s)=O(s^4)=O((t-t_\star)^2)$, $\varphi(t)\in C^2[t_\star,t_\star+\varepsilon)$.
\vspace{0.6 em}

Step 2. By the first-order Taylor expansion of $u(t,x)$ at $(t_\star,x_\star)$, one has
    \begin{equation*}
    \begin{aligned}
        |u(t,x)-u_\star|&=|-a(\alpha_\pm-\alpha_\star)+v_\star(t-t_\star)+o(t-t_\star)|.\\
    \end{aligned}
\end{equation*}
For $(t,x)\in\Omega_1\cup\Omega_2$, it follows from Lemma \ref{lemma3} that $\alpha_\pm-\alpha_\star=O(s)$. Therefore, it holds that
$$ |u(t,x)-u_\star|=O(s)=O(d^\frac{1}{6}) .$$
For $(t,x)\in\Omega_3\cup\Omega_5$, by Lemma \ref{lemma5}, one has
$$ |u(t,x)-u_\star|=O(\xi)=O(d^\frac{1}{6}) .$$
For $(t,x)\in\Omega_4$, Lemma \ref{lemma4} implies
$$ |u(t,x)-u_\star|=O(\bar{s})=O(d^\frac{1}{6}) .$$
Since $\partial_\alpha u(t,x(t,\alpha))=\partial_x u(t,x(t,\alpha))\partial_\alpha x(t,\alpha)$ and $\partial_\alpha u(t,x(t,\alpha))=-a+O(s)$, one has
\begin{equation*}
    \begin{aligned}
       \partial_x u(t,x)&=(-a+O(s))/\partial_\alpha x(t,\alpha).\\
    \end{aligned}
\end{equation*}
This, together with$$ \partial_\alpha x(t,\alpha)=-a(t-t_\star)+3b(\alpha-\alpha_\star)^2+o\big((t-t_\star)^2+(\alpha-\alpha_\star)^2\big)=O(s^2),$$
where \(a>1\) and \(b>0\) are as in Lemma \ref{lemma2}, yields
$$ |\partial_x u(t,x)|=O(s^{-2})=O(d^{-\frac{1}{3}}).$$
It follows from $\partial_\alpha x(t,\alpha)=O(s^2)$ and $\partial_\alpha u(t_\star,\alpha_\star)=-a\neq0$ that \[v\partial_\alpha x-u\partial_\alpha u=au_\star+O(s)=O(1),\]
 therefore,
 \begin{equation*}
    \begin{aligned}
       |\partial_t u(t,x)|&=|v-u\partial_x u|=|v\partial_\alpha x-u\partial_\alpha u|/|\partial_\alpha x|=O(d^{-\frac{1}{3}}).\\
    \end{aligned}
\end{equation*}

The analysis of $v$ and its derivatives is established next. Since \[\partial_\alpha v(t_\star,\alpha_\star)=0,\qquad \partial_\alpha^2 v(t_\star,\alpha_\star)=0,\]
the Taylor expansions of $v(t,x(t,\alpha))  $ and $\partial_\alpha v(t,x(t,\alpha))$ at point $(t_\star,\alpha_\star)$ are
\begin{align*}
v(t, x(t, \alpha)) &= v_\star - u_\star (t-t_\star) + a (t-t_\star) (\alpha-\alpha_\star) + \left( \frac{1}{6}v_0'''(\alpha_\star) - b \right) (\alpha-\alpha_\star)^3 \\
&\quad - \frac{v_\star}{2}(t-t_\star)^2 + \left( \frac{1}{24}v_0^{(4)}(\alpha_\star) - \frac{c}{4} \right) (\alpha-\alpha_\star)^4 + O(|t-t_\star|^{5/2}),
\end{align*} and
\[\partial_\alpha v(t,x(t,\alpha))= a(t-t_\star)+\big(\frac{1}{2}v'''_0(\alpha_\star)-3b\big)(\alpha-\alpha_\star)^2+O(|t-t_\star|^{3/2})  .\]
For $(t,x)\in\Omega_1\cup \Omega_2$, it follows from \eqref{equ17} that $\partial_\alpha v=O(s^2)$. Therefore, it holds that 
\begin{equation*}
    \begin{aligned}
       |\partial_x v(t,x)|&=|\partial_\alpha v(t,x(t,\alpha))/\partial_\alpha x(t,\alpha)|=|O(s^2)/\partial_\alpha x(t,\alpha)|=O(1) 
    \end{aligned}
\end{equation*}
and \begin{equation*}
    \begin{aligned}
        |v(t,x)-v_\star|&=O(t-t_\star)=O(d^\frac{1}{3}) .\\
    \end{aligned}
\end{equation*}
Furthermore, one has
\begin{equation*}
    \begin{aligned}
       |\partial_t v(t,x)|&=|-u-u\partial_x v|=|u_\star+O(s)||\partial_\alpha x+\partial_\alpha v|/|\partial_\alpha x|.\\
    \end{aligned}
\end{equation*}
A direct computation yields 
\begin{equation*}
    \begin{aligned}
        \partial_\alpha v(t,x(t,\alpha))+\partial_\alpha x(t,\alpha)
=&\frac{1}{2}v^{\prime\prime\prime}_0(\alpha_\star)(\alpha-\alpha_\star)^2+o((\alpha-\alpha_\star)^2)=O(s^2).
    \end{aligned}
\end{equation*}
This, together with $\partial_\alpha x(t,\alpha)=O(s^2)$, gives \(|\partial_t v(t,x)|=O(1)\).

For $(t,x)\in\Omega_3\cup\Omega_5$, take \(|\nu_1|\le\delta_2<1\), by Lemma \ref{lemma5}, one has
\begin{equation*}
    \begin{aligned}
        &\partial_\alpha x(t,\alpha)=(a\nu_1+3b^{\frac{1}{3}})\xi^2+O(\xi^2\nu_1^2+\xi^3)=O(d^{\frac{1}{3}}),\\
        &\partial_\alpha v(t,x(t,\alpha))=\big(\frac{1}{2}v^{\prime\prime\prime}_0(\alpha_\star)-3b\big)b^{-\frac{2}{3}}\xi^2+O(|\nu_1|\xi^2+\xi^3)=O(\xi^2)=O(d^{\frac{1}{3}}),\\
        &\partial_\alpha v(t,x(t,\alpha))+\partial_\alpha x(t,\alpha)=\frac{1}{2}v_0^{\prime\prime\prime}(\alpha_\star)b^{-\frac{2}{3}}\xi^2+o((t-t_\star)+\xi^2)=O(d^{\frac{1}{3}}).
    \end{aligned}
\end{equation*}
Hence it holds that $$|\partial_x u(t,x)|=O(\xi^{-2})=O(d^{-\frac{1}{3}}),\quad|\partial_t u(t,x)|=O(d^{-\frac{1}{3}})$$
and
$$|\partial_x v(t,x)|=O(1) ,\quad \partial_t v(t,x(t,\alpha))=O(1).$$

For $(t,x)\in\Omega_4$, by Lemma \ref{lemma4}, the above estimates still hold.\vspace{0.5 em}

Moreover, if $u_\star=0$, it follows from the Taylor expansion of $v(t,x(t,\alpha))$ at $(t_\star,\alpha_\star)$ that $$|v(t,x(t,\alpha))-v_\star|=|a(t-t_\star)(\alpha-\alpha_\star)+O((\alpha-\alpha_\star)^3+(t-t_\star)^2)|=O(d^\frac{1}{2})$$
and
\begin{equation*}
    \begin{aligned}
       |\partial_t v(t,x)|&=\left|-\frac{1}{2}a v_0^{\prime\prime\prime}(\alpha_\star)(\alpha-\alpha_\star)^3+o(\alpha-\alpha_\star)^3\right|/\left|\partial_\alpha x(t,\alpha)\right|=O(d^{\frac{1}{6}}).
    \end{aligned}
\end{equation*}
\vspace{0.01 em}

Step 3. We first determine the jumps and verify \eqref{equ10}, then establish local boundedness and finite total variation, and finally verify the two measure equations in Definition~\ref{def:volpert}.

Set $s=\sqrt{t-t_\star}$ and $A=\sqrt{a/b}$. By \eqref{equ17} and $\lambda=O(s)$, then $\alpha_\pm=\alpha_\star\pm As+O(s^2)$. Hence \eqref{equ6} gives
\[
u^-=u_\star+aAs+O(s^2),\qquad
u^+=u_\star-aAs+O(s^2).
\]
Thus $[u]<0$ for small $s>0$, and $\varphi'=\bar u$ implies $u^+<\varphi'<u^-$. Set $h(\alpha)=\alpha+v_0(\alpha)$. Since $x(t,\alpha_+)=x(t,\alpha_-)=\varphi(t)$, it follows from \eqref{equ7} that one has
\[
[v]=h(\alpha_+)-h(\alpha_-)
=\frac{1}{3}v_0'''(\alpha_\star)A^3s^3+O(s^4)>0,
\]
where $h'(\alpha_\star)=h''(\alpha_\star)=0$ has been used.

We verify the weak formulation near $P_\star=(t_\star,x_\star)$. Choose a sufficiently small rectangle 
\[
Q=I\times(x_\star-\delta,x_\star+\delta) \text{ with }
 I=(t_\star-\varepsilon,t_\star+\varepsilon) \text{ and } \varepsilon\in(0,t_\star).
\]
Hence all initial coordinates \(\alpha(t,x)\) used to define the solution lie in $K=[\alpha_\star-\rho,\alpha_\star+\rho]$ for a fixed $\rho>0$, and the shock remains inside the spatial interval.  Set
\[
U(t,\alpha)=u(t,x(t,\alpha)),
\qquad
V(t,\alpha)=v(t,x(t,\alpha)).
\]
It follows from \eqref{equ6} that one has,
\[
\begin{aligned}
	U_\alpha(t,\alpha)
	&=u_0'(\alpha)\cos t+v_0'(\alpha)\sin t,\qquad
	V_\alpha(t,\alpha)=-u_0'(\alpha)\sin t+v_0'(\alpha)\cos t.
\end{aligned}
\]
Define
\[
M:=2\max_{\alpha\in K}
\bigl(|u_0(\alpha)|+|v_0(\alpha)|\bigr)<\infty\quad\text{and} \quad C_K:=2\int_K(|u_0'|+|v_0'|)\,d\alpha
<\infty.
\]
Consequently,
\begin{equation}\label{eq:part3-label-bounds}
	\begin{aligned}
		\sup_{I\times K}(|U|+|V|)
		\le M<\infty,\qquad \sup_{t\in I}\int_K(|U_\alpha|+|V_\alpha|)\,d\alpha
		\le C_K<\infty.
	\end{aligned}
\end{equation}
In particular,
\[
\|\,|u|+|v|\,\|_{L^\infty(Q)}\le M.
\]
For $t<t_\star$, the characteristic \(x(t,\alpha)\) is strictly increasing on the relevant interval of initial coordinates. For $t>t_\star$, the solution uses $\alpha_-(t,x)$ for $x<\varphi(t)$ and $\alpha_+(t,x)$ for $x>\varphi(t)$. On the corresponding intervals, it holds that
\[
J(t,\alpha):=x_\alpha(t,\alpha)>0,
\qquad
dx=J\,d\alpha,
\qquad
u_x^{\mathrm{reg}}=\frac{U_\alpha}{J},
\qquad
v_x^{\mathrm{reg}}=\frac{V_\alpha}{J}.
\]
Therefore, one has
\[
\int_{Q_t}
\bigl(|u_x^{\mathrm{reg}}|+|v_x^{\mathrm{reg}}|\bigr)\,dx
\le
2\int_K\bigl(|U_\alpha|+|V_\alpha|\bigr)\,d\alpha
\le 2C_K
\]
for almost every $t\in I$, where $Q_t=\{x:(t,x)\in Q\}$, and hence
\begin{equation}\label{eq:part3-space-integrability}
	\iint_Q
	\bigl(|u_x^{\mathrm{reg}}|+|v_x^{\mathrm{reg}}|\bigr)
	\,dt\,dx
	\le 2|I|C_K<\infty.
\end{equation}
The classical equations off the shock give
\[
u_t^{\mathrm{reg}}=v-u u_x^{\mathrm{reg}},
\qquad
v_t^{\mathrm{reg}}=-u-u v_x^{\mathrm{reg}},
\]
and therefore
\begin{equation}\label{eq:part3-time-integrability}
	\begin{aligned}
		\iint_Q
		\bigl(|u_t^{\mathrm{reg}}|+|v_t^{\mathrm{reg}}|\bigr)
		\,dt\,dx
		&\le M|Q|
		+M\iint_Q
		\bigl(|u_x^{\mathrm{reg}}|+|v_x^{\mathrm{reg}}|\bigr)
		\,dt\,dx<\infty.
	\end{aligned}
\end{equation}
The remaining contributions to the total variation come from the jumps. Since $\varphi'=\bar u$,
\begin{equation}\label{eq:part3-jump-integrability}
	\int_{t_\star}^{t_\star+\varepsilon}
	(1+|\varphi'|)(|[u]|+|[v]|)\,dt
	\le 2M(1+M)\varepsilon<\infty.
\end{equation}

To prove \eqref{volpert3} at \(P_\star\), fix $f\in\{u,v\}$ and $\psi\in C_c^\infty(Q)$. For $0<r<\min\{\varepsilon,\delta\}$, let $Q_r=Q\setminus\overline{B_r(P_\star)}$ and split it into
\[
\Omega_r^0=Q_r\cap\{t<t_\star\},\qquad
\Omega_r^\pm
=Q_r\cap\{t>t_\star,\ \pm(x-\varphi(t))>0\}.
\]

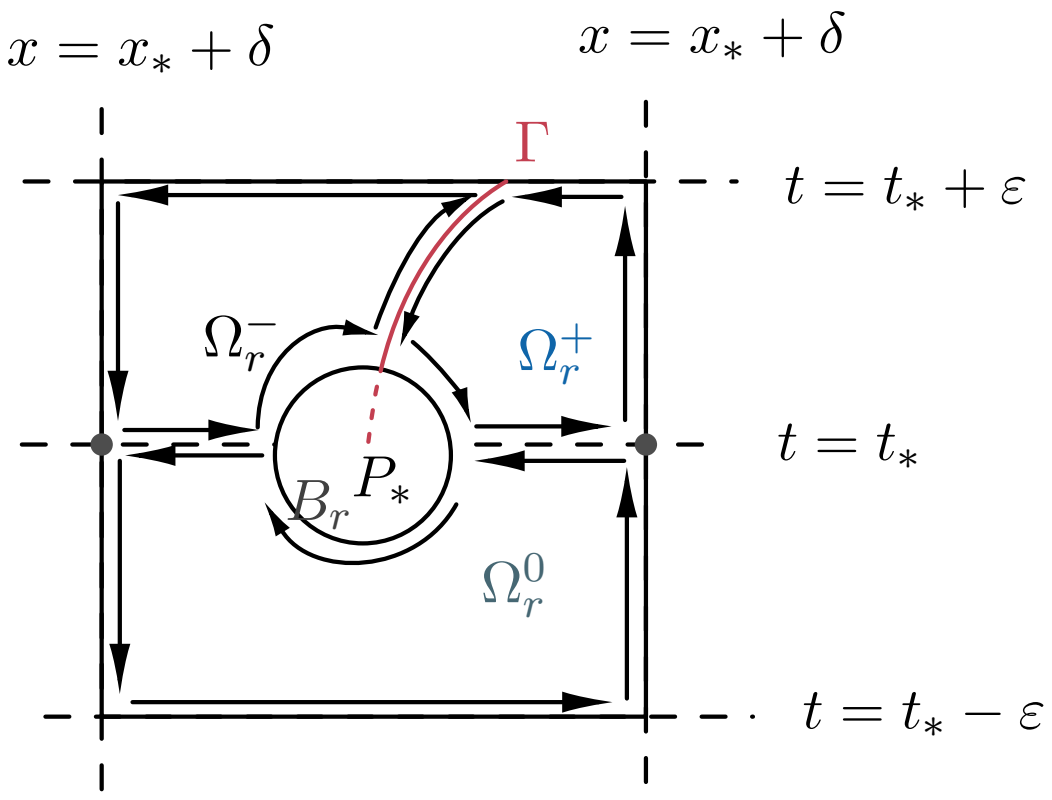
\begin{figure}[htbp]
	\centering
    \begin{tikzpicture}[
		x=0.6 cm,
		y=0.6 cm,
		line cap=round,
		line join=round,
		every node/.style={font=\small},
		boundary/.style={line width=0.8pt},
		guide/.style={line width=0.8pt,dash pattern=on 4.5pt off 5pt},flow/.style={line width=0.8pt,-{Latex[length=3.5mm,width=1.4mm]}},thinflow/.style={line width=.8pt,-{Latex[length=2.5mm,width=1.1mm]}}]
		
		\coordinate (BL) at (0,0);
		\coordinate (BR) at (6,0);
		\coordinate (TR) at (6,5.9);
		\coordinate (TL) at (0,5.9);
		
		\coordinate (C) at (2.88,2.88);
		\def\rad{0.97}
		
		\draw[guide] (-.85,5.9) -- (7.0,5.9);
		\draw[guide] (-.88,3.0) -- (6.72,3.0);
		\draw[guide] (-.62,0) -- (7.18,0);
		
		\draw[guide] (0,-.8) -- (0,6.78);
		\draw[guide] (6,-.72) -- (6,6.88);
		\draw[boundary] (BL) rectangle (TR);
		\fill[black!70] (0,3.0) circle (2.1pt);
		\fill[black!70] (6,3.0) circle (2.1pt);
		\draw[flow] (4.12,5.75) -- (.15,5.75);
		\draw[flow] (5.73,5.73) -- (4.49,5.73);
		\draw[flow] (.18,5.66) -- (.18,3.23);
		\draw[flow] (.20,2.82) -- (.20,.22);
		\draw[flow] (.34,.16) -- (5.66,.16);
		\draw[flow] (5.79,.20) -- (5.79,2.78);
		\draw[flow] (5.77,3.27) -- (5.77,5.66);
		\draw[flow] (.25,3.16) -- (1.76,3.16);
	\draw[flow] (1.77,2.88) -- (.23,2.88);
		\draw[flow] (4.13,3.20) -- (5.65,3.20);
		\draw[flow] (5.76,2.82) -- (4.08,2.82);
		\draw[fill=white,line width=0.8pt](C) circle[radius=\rad];
	\draw[thinflow](1.72,3.19).. controls (1.73,3.98) and (2.32,4.37) ..(3.08,4.20);
		\draw[thinflow](3.02,4.29).. controls (3.28,5.03) and (3.61,5.49) ..(4.15,5.78);
		\draw[thinflow](4.42,5.68).. controls (3.88,5.40) and (3.51,4.69) ..(3.28,4.05);
		\draw[thinflow](3.43,4.13).. controls (3.75,3.86) and (3.97,3.53) ..(4.08,3.21);
		\draw[thinflow](3.91,2.34).. controls (3.47,1.55) and (2.31,1.52) ..(1.78,2.39);
	\draw[gammared,line width=0.8pt](3.08,3.83).. controls (3.32,4.84) and (3.88,5.56) ..(4.46,5.90);
		\draw[gammared,line width=0.8pt,dash pattern=on 1.5pt off 3pt](2.94,3.03).. controls (2.98,3.34) and (3.02,3.62) ..(3.08,3.83);
        \node[anchor=south] at (.43,6.84){$x=x_*+\delta$};
		\node[anchor=south] at (6.73,6.98){$x=x_*+\delta$};
		\node[anchor=west] at (7.28,5.81){$t=t_*+\varepsilon$};
		\node[anchor=west] at (7.20,2.98){$t=t_*$};
		\node[anchor=west] at (7.48,.02){$t=t_*-\varepsilon$};
		\node[text=gammared] at (4.75,6.34){$\Gamma$};		
		\node at (1.55,4.15){$\Omega_r^{-}$};
		\node[text=omegablue] at (5.02,4.00){$\Omega_r^{+}$};
        \node[text=omegagray] at (4.55,1.45){$\Omega_r^{0}$};
		\node at (3.10,2.60)
		{$P_*$};
		
		\node[text=black!75] at (2.40,2.34)
		{$B_r$};
		
	\end{tikzpicture}
    \caption{Partition of region \(Q_r\)}
\end{figure}

On each subdomain, with outward normal $\mathbf{n}=(n_t,n_x)$, along the shock,
\[
\mathbf{n}^-=(n_t^-,n_x^-)=\frac{(-\varphi',1)}{\sqrt{1+\varphi'^2}},\qquad
\mathbf{n}^+=-\mathbf{n}^-,\qquad
dS=\sqrt{1+\varphi'^2}\,dt.
\]
Therefore, for \(\sigma=0,-,+\) and \(\ell=t,x\), one has
\begin{equation}\label{equ:Integration by parts}
    -\iint_{\Omega_r^\sigma}f\psi_\ell\,dt\,dx
=\iint_{\Omega_r^\sigma}f_\ell^{\mathrm{reg}}\psi\,dt\,dx
-\int_{\partial\Omega_r^\sigma}f\psi n_\ell\,dS.
\end{equation}
For \(\sigma=\pm\), it follows from \eqref{equ:Integration by parts} that one has
\begin{equation*}
    \begin{aligned}
         -\iint_{\Omega_r^\pm}f\psi_\ell\,dt\,dx=&\iint_{Q_r\cap\Omega_r^\pm}f_\ell^{\mathrm{reg}}\psi\,dt\,dx-\int_{\partial\Omega_r^\pm\cap \partial Q_r}f\psi  n_\ell\, dS\mp\int_{x_\star\pm r}^{x_\star\pm\delta}f(t_\star+,x)\psi \,dx\\
         &-\int_{ Q_r\cap\Gamma}f^\pm\psi n_\ell^\pm\, dS-\int_{\partial\Omega_r^\pm\cap \partial B_r(P_\star)}f\psi \nu_\ell\, dS,
    \end{aligned}
\end{equation*}
where \((\nu_t,\nu_x)=-\frac{1}{r}(t-t_\star,x-x_\star)\) is the outward unit normal to \(B_r(P_\star)\).

For \(\sigma=0\), it holds that
\begin{equation*}
    \begin{aligned}
         -\iint_{\Omega_r^0}f\psi_\ell\,dt\,dx=&\iint_{Q_r\cap\Omega_r^0}f_\ell^{\mathrm{reg}}\psi\,dt\,dx-\int_{\partial\Omega_r^0\cap \partial Q_r}f\psi  n_\ell\, dS+\int_{x_\star+r}^{x_\star+\delta}f(t_\star-,x)\psi\,dx\\
         &+\int_{x_\star-\delta}^{x_\star-r}f(t_\star-,x)\psi\,dx-\int_{\partial\Omega_r^0\cap \partial B_r(P_\star)}f\psi \nu_\ell\, dS.
    \end{aligned}
\end{equation*}
Since $\psi$ is compactly supported in $Q$, we obtain
\[\int_{\partial\Omega_r^\sigma\cap \partial Q_r}f\psi  n_\ell\, dS=0,\qquad \text{for } \sigma=0,-,+.\]
It follows from $f(t_\star-,x)=f(t_\star+,x)$ for $x\ne x_\star$ that
\[\int_{x_\star+r}^{x_\star+\delta}\big(-f(t_\star+,x)+f(t_\star-,x)\big)\psi\,dx+\int_{x_\star-\delta}^{x_\star-r}\big(-f(t_\star+,x)+f(t_\star-,x)\big)\psi\,dx=0.\]
For the integral terms on \(\partial B_r(P_\star)\), we have
\[\left|\int_{\partial\Omega_r^\sigma\cap \partial B_r(P_\star)}f\psi \nu_\ell\, dS\right|\le2\pi r\Vert f|\Vert_{L^\infty(Q)}\Vert \psi|\Vert_{L^\infty(Q)}\to 0,\quad \text{as } r\to 0.\]
Therefore, for \(\ell=x,t\), one has
\begin{equation}
    \label{equ:integral}
-\iint_{\Omega_r}f\psi_\ell\,dt\,dx=\iint_{Q_r}f_\ell^{\mathrm{reg}}\psi\,dt\,dx+\int_{Q_r\cap\Gamma}[f]\psi n_\ell^-\, dS+\int_{ \partial B_r(P_\star)}f\psi \nu_\ell\, dS.
\end{equation}
Letting $r\to0$ in \eqref{equ:integral} yields
\begin{equation}\label{inequ-distribution}
	\begin{aligned}
		-\iint_Q f\psi_x\,dt\,dx
		&=\iint_Q f_x^{\mathrm{reg}}\psi\,dt\,dx
		+\int_{t_\star}^{t_\star+\varepsilon}
		[f]\psi(t,\varphi(t))\,dt,\\
		-\iint_Q f\psi_t\,dt\,dx
		&=\iint_Q f_t^{\mathrm{reg}}\psi\,dt\,dx
		-\int_{t_\star}^{t_\star+\varepsilon}
		\varphi'[f]\psi(t,\varphi(t))\,dt.
	\end{aligned}
\end{equation}
Consequently, one has
\begin{equation}\label{eq:part3-distributional-derivatives}
	D_xf=f_x^{\mathrm{reg}}\,dt\,dx+[f]\delta_\Gamma,\qquad
	D_tf=f_t^{\mathrm{reg}}\,dt\,dx-\varphi'[f]\delta_\Gamma.
\end{equation}

The integrable classical derivatives and finite jump measures above imply $(u,v)\in BV(Q)\cap L^\infty(Q)$. It remains to verify \eqref{volpert1}.

The same integration-by-parts argument applied to $u^2/2$ yields
\[
D_x\!\left(\frac{u^2}{2}\right)
=u u_x^{\mathrm{reg}}\,dt\,dx
+\frac12[u^2]\delta_\Gamma.
\]
Under the Volpert convention, one has
\[
\begin{aligned}
	(uD_xv)_{\mathrm V}
	&=
	u v_x^{\mathrm{reg}}\,dt\,dx
	+\left(\int_0^1(u^-+\theta[u])\,d\theta\right)
	[v]\delta_\Gamma=
	u v_x^{\mathrm{reg}}\,dt\,dx
	+\bar u[v]\delta_\Gamma.
\end{aligned}
\]
Since the classical equations hold off $\Gamma$, it follows that
\[
\begin{aligned}
	D_tu+D_x\!\left(\frac{u^2}{2}\right)-v\,dt\,dx
	&=
	\left(-\varphi'[u]+\frac12[u^2]\right)\delta_\Gamma=(\bar u-\varphi')[u]\delta_\Gamma=0,\\
	D_tv+(uD_xv)_{\mathrm V}+u\,dt\,dx
	&=(\bar u-\varphi')[v]\delta_\Gamma=0.
\end{aligned}
\]
Together with the previously established inequality
\[
u^+(t)<\varphi'(t)<u^-(t),
\qquad t_\star<t<t_\star+\varepsilon,
\]
we get the existence of the local weak-solution. Hence the proof of Theorem~\ref{theorem} is completed.
\end{proof}
\appendix
\section{Comparisons with the Burgers Equation}
We consider the following system
\begin{equation}\label{equ k}
\begin{cases}
     \partial_t u+u\partial_x u=kv ,\\
    \partial_t v+u\partial_x v=-ku  ,  \\
\end{cases} 
\end{equation}
where $k$ is the inverse Rossby number and measures the strength of the rotation. Then, the same approach yields that, along with the characteristics, 
\begin{equation}
    \begin{aligned}
       x(t,\alpha)=\alpha+\frac{u_0(\alpha)}{k}\sin(kt)+\frac{v_0(\alpha)}{k}(1-\cos(kt)).
    \end{aligned}
\end{equation}
Assume that 
\begin{equation}
\min u'_0=u_0'(\alpha_*)=-p<0,\quad v_0'(\alpha_*)=q.
\end{equation}
Then, the solution develops a singularity at 
\begin{equation}
T_k=\frac2k\arctan\left(
\frac{k}{p+\sqrt{p^2-k(k+2q)}}
\right),
\end{equation}
provided that
\begin{equation}
0<k\leq \sqrt{p^2+q^2}-q.
\end{equation}
For the Burgers equation
\begin{equation}
    u_t+uu_x=0,\quad u(0,x)=u_0(x),
\end{equation}
the solution develops a shock at $T_B=\frac{1}{p}$.
\begin{itemize}
    \item If $q\geq0$, then $T_k(\alpha)>T_B$ and is strictly increasing in $k$.
    \item If $q<0$, then $T_k(\alpha)$ first decreases and subsequently increases as $k$ increases. 
\end{itemize}
Thus, increasing the rotation strength may either promote or delay the singularity formation.
Moreover, if
\begin{equation}
k>
\sup_{\alpha\in\mathbb R}
\left(
\sqrt{u_0'(\alpha)^2+v_0'(\alpha)^2}
-v_0'(\alpha)
\right),
\end{equation}
then \eqref{equ k} admit global solutions. Hence, sufficiently strong rotation prevents gradient singularity formation.

Furthermore, suppose that the initial data satisfy the
nondegeneracy assumptions of Theorem~\ref{theorem}, with the compatibility condition
\begin{equation}
v_0'(\alpha_*)=-k.
\end{equation}
The same approach can be applied to the system \eqref{equ k} to construct the shock wave. 

{\bf Acknowledgements.}
The research of Xie is partially supported by National Key R\&D Program of China 2024YFA1013302, NSFC grants 12426203 and 12571238. 

\bibliographystyle{plain}
	\bibliography{references}
\end{document}